\documentclass[11pt]{amsart}
\usepackage{amsmath,amssymb,amsthm,mathtools}
\usepackage{graphicx}
\IfFileExists{lmodern.sty}{\usepackage{lmodern}}{}
\usepackage{xcolor}
\usepackage{bm}
\usepackage{tikz}
\usepackage{enumitem}
\usepackage{hyperref}
\hypersetup{hidelinks,pdftitle={Twists of folded Hitchin representations and genus-two surface subgroups in uniform lattices of SL(n,R)},pdfauthor={Qiliang Luo and Chenglong Yu}}

\newtheorem{corollary}{Corollary}[section]
\newtheorem{theorem}[corollary]{Theorem}
\newtheorem{lemma}[corollary]{Lemma}
\newtheorem{proposition}[corollary]{Proposition}

\newtheorem{definition}[corollary]{Definition}

\newtheorem{question}[corollary]{Question}
\theoremstyle{remark}
\newtheorem{remark}{Remark}

\newcommand{\RR}{\mathbb{R}}

\newcommand{\CC}{\mathbb{C}}
\newcommand{\ZZ}{\mathbb{Z}}
\newcommand{\SL}{\operatorname{SL}}
\newcommand{\PSL}{\operatorname{PSL}}

\newcommand{\diag}{\operatorname{diag}}

\newcommand{\Flag}{\operatorname{Flag}}

\title[The twist method]{Genus two surface subgroups in uniform lattices of \(\PSL_n(\RR)\)}
\author[ Luo]{Qiliang Luo}
\address{Qiuzhen College, Tsinghua University, Beijing, China}
\email{lql23@mails.tsinghua.edu.cn}

\author[ Yu]{Chenglong Yu}
\address{Center for Mathematics and Interdisciplinary Sciences, Fudan University and
Shanghai Institute for Mathematics and Interdisciplinary Sciences (SIMIS), Shanghai, China}
\email{yuchenglong@simis.cn}

\begin{document}
\begin{abstract}
Given any uniform lattice $\Gamma$ in $\PSL_n(\RR)$ with $n> 3$, we show that there exists a genus two surface subgroup in $\Gamma$ that is \(P_1\)-Anosov when \(n\) is odd, \(P_2\)-Anosov when \(n\) is even. This solves the surface subgroup problem in every uniform lattice in $\PSL_n(\RR)$ when $n>3$. We construct this subgroup by folding a Hitchin one-holed torus in the lattice and twisting along the boundary of the torus.
\end{abstract}
\maketitle

\section{Introduction}\label{sec:intro}
Throughout the paper, let $\Gamma$ denote a uniform lattice in $\PSL_n(\RR)$ with $n\geq 4$. A surface subgroup in $\Gamma$ is a monomorphism $\rho:\pi_1(\Sigma)\to\Gamma$, where $\Sigma$ is a closed surface with genus $\geq 2$.   The purpose of this paper is to prove the following theorem.
\begin{theorem}
\label{thm: main}
	Suppose $\Gamma$ is a uniform lattice in $\PSL_n(\RR)$ with $n\geq 4$. There exists a genus two surface group monomorphism
	\[
	\rho:\pi_1(\Sigma_2)\to \Gamma.
	\]
	Moreover, the surface group representation is \(P_1\)-Anosov when \(n\) is odd, \(P_2\)-Anosov when \(n\) is even, and it is not a Hitchin representation.
\end{theorem}

In their breakthrough work Kahn--Markovi\'c~\cite{KM-surface group} constructed almost geodesic surfaces in closed hyperbolic $3$-manifolds, which implies the existence of surface subgroups in uniform lattices in $\operatorname{PSL}_2(\CC)$. This method was then extended to general rank-one Lie groups by Hamenst\"adt~\cite{Hamenstaedt2015} and Kahn-Rao~\cite{KR2026}, and was extended to higher rank Lie groups satisfying a \emph{flip assumption} by Kahn--Labourie--Mozes~\cite{KLM2024}. However, this flip assumption fails for $ \SL_{n}(\RR)$.  For specific families of lattices in \(\SL_n(\RR)\), surface subgroups were also constructed by Long, Reid, and Thistlethwaite~\cite{LRT2011}, Audibert~\cite{Audibert2025}, and Audibert, Douba, Lee, and Marquis~\cite{ADLM2025}.
\begin{question}
	Does every uniform lattice in $\SL_3(\RR)$ admit a surface subgroup? Does every uniform lattice in $\PSL_n(\RR)$ admit a Hitchin surface subgroup?
\end{question}
\subsection{Amalgamated Hitchin representations}\label{subsec:amalgam}
Let \(\Sigma\) denote a closed oriented surface, and let \(\gamma\subset\Sigma\) be an essential separating simple closed curve dividing \(\Sigma\) into two subsurfaces \(\Sigma^+\) and \(\Sigma^-\), each with boundary \(\gamma\). Fix a basepoint on \(\gamma\) and a direction around it. By van Kampen
\begin{equation}\label{eq:amalgam}
 \pi_1(\Sigma)=\pi_1(\Sigma^+)*_{\langle\gamma\rangle}\pi_1(\Sigma^-).
\end{equation}

\begin{definition}\label{def:amalgam}
A representation \(\eta\colon\pi_1(\Sigma)\to\PSL_n(\RR)\) is said to be an \emph{amalgamated Hitchin representation along \(\gamma\)} if the restricted representations
\[
 \eta^+\colon\pi_1(\Sigma^+)\longrightarrow\PSL_n(\RR)
 \qquad\text{and}\qquad
 \eta^-\colon\pi_1(\Sigma^-)\longrightarrow\PSL_n(\RR)
\]
are both Hitchin representations of surfaces with one boundary \(\gamma\).
\end{definition}

Suppose \(\eta\) is an amalgamated Hitchin representation along \(\gamma\) with restrictions \(\eta^\pm\) to \(\pi_1(\Sigma^\pm)\), so \(\eta=\eta^+*\eta^-\). Let \(Z(C)\) be the centralizer of the loxodromic element \(C=\eta(\gamma)\) in \(\PSL_n(\RR)\). Let \(Z^0(C)\) denote the identity component of \(Z(C)\). There is a diffeomorphism \(\exp\colon\mathfrak a\to Z^0(C)\), where \(\mathfrak a\) is the corresponding Cartan subalgebra.

\begin{definition}\label{def:twist}
 For any \(h\in Z(C)\), the \emph{twist} of \(\eta\) along \(h\) is the representation
\begin{equation}\label{eq:twistformula}
 \eta_h:=\eta^+*(h\eta^-h^{-1})\colon\pi_1(\Sigma)\longrightarrow\PSL_n(\RR).
\end{equation}
\end{definition}

An amalgamated Hitchin representation may not be injective. The following theorem shows that if it is \emph{folded}, which is defined in Definition \ref{def: folded}, then the twisted representations can be injective.

\begin{theorem}\label{thm:twist}
Suppose \(n\ge4\) and \(\eta\colon\pi_1(\Sigma)\to\PSL_n(\RR)\) is an amalgamated Hitchin representation along \(\gamma\) that is folded. Then there exists a nonempty open cone \(\Omega\subset\mathfrak a\) such that, for any direction \(h\in\Omega\) and any sufficiently large integer \(N>0\), the twisted representation \(\eta_{\exp(Nh)}\) is  \(P_1\)-Anosov when \(n\) is odd, and \(P_2\)-Anosov when \(n\) is even.
\end{theorem}

\subsection{Proof of Theorem~\ref{thm: main}}\label{subsec:proof-main}
Let \(\Gamma\) denote a uniform lattice in \(\PSL_n(\RR)\), and consider \(\Sigma_2\) as the double of a one-holed torus \(\Sigma_{1,1}\) along its boundary \(\gamma\). A Hitchin \(\Sigma_{1,1}\) surface subgroup in \(\Gamma\) can be constructed using dynamics method, see \cite{KM-surface group,KM-correction, KLM2024}. We will use this fact without proof.

\begin{proposition}\label{lem:torus}
There exists a monomorphism \(\eta_0\colon\pi_1(\Sigma_{1,1})\to\Gamma\) such that the induced representation \(\pi_1(\Sigma_{1,1})\to\PSL_n(\RR)\) is a Hitchin representation.
\end{proposition}

Let \(\operatorname{Fold}\colon\Sigma_2\to\Sigma_{1,1}\) be the folding map, and let \(\operatorname{Fold}_*\colon\pi_1(\Sigma_2)\to\pi_1(\Sigma_{1,1})\) be the induced homomorphism. Using the Hitchin representation \(\eta_0\colon\pi_1(\Sigma_{1,1})\to\Gamma\) from the above proposition, the representation
\[
 \eta:=\eta_0\circ\operatorname{Fold}_*\colon\pi_1(\Sigma_2)\longrightarrow\Gamma\hookrightarrow\PSL_n(\RR)
\]
is an amalgamated Hitchin representation along \(\gamma\) and is folded (see Remark \ref{rmk: folding}). Set \(Z_\Gamma^0(C):=\Gamma\cap Z^0(C)\) for \(C=\eta(\gamma)\). Since \(\Gamma\) is a uniform lattice, \(Z_\Gamma^0(C)<Z^0(C)\) has full rank , so there exists $h\in\Omega$ such that \(\exp(h)\in Z_\Gamma^0(C)\), where \(\Omega\subset\mathfrak a\) is the open cone of Theorem~\ref{thm:twist}. By Theorem~\ref{thm:twist}, for all sufficiently large positive integers \(N\), the twisted representation
\[
 \rho:=\eta_{\exp(N h)}\colon\pi_1(\Sigma_2)\to\Gamma\hookrightarrow\PSL_n(\RR)
\]
is \(P_1\)-Anosov when \(n\) is odd, and \(P_2\)-Anosov when \(n\) is even. In particular, the representation is faithful.
\par The representation is not Hitchin, because it can be deformed to the representation $\eta=\eta_0\circ \operatorname{Fold}_*$, which is not faithful. This completes the proof of Theorem~\ref{thm: main}.
\subsection{Outline}
The remainder of the paper is organized as follows. Section 2 studies Hitchin representations of surfaces with boundary. 
\par Sections 3 and 4 are devoted to proving Theorem \ref{thm:twist}. In Section 3, we first prove the injective property of the twisted representations. Then, in Section 4, we prove the stronger Anosov property. 
\subsection{Acknowledgment} 
The first author would like to thank Vladimir Markovi\'c for his support and useful suggestions. The second author is supported by the national key research and development program of China (No. 2022YFA1007100) and NSFC 12201337. 

\section{Hitchin representations}
This section investigate  Hitchin representations for surfaces with one boundary component. Let $\Sigma$ be a closed surface and denote $\Sigma^+$ to be a subsurface with boundary curve $\gamma$. 

\subsection{Frenet flag curve, positive basis}
A representation \(\rho:\pi_1(\Sigma)\to\SL_n(\RR)\) of a closed surface is a \emph{Hitchin representation} if it can be deformed to a higher Fuchsian representation. Let $\Flag$ denote the space of complete flags in $\RR^n$. Labourie~\cite{Labourie2006} proved that there is a continuous $\rho$-equivariant Frenet flag curve \(\xi\) on the boundary 
\[\xi:\partial\pi_1(\Sigma)\cong S^1\to\Flag,\]
ssatisfying the following Frenet properties: fix positive integers $d_1,\ldots,d_k$ such that
$d=d_1+\cdots+d_k\leq n$

\begin{itemize}
    \item for any pairwise distinct points
    $x_1,\ldots,x_k\in\partial\pi_1(\Sigma)$, the sum
    \[
        \xi^{d_1}(x_1)+\cdots+\xi^{d_k}(x_k)
    \]
    is direct, where $\xi^i(x)$ is the $i$-dimensional subspace in the flag $\xi(x)$.

    \item for every $x\in\partial\pi_1(\Sigma)$, as the pairwise distinct
    points $x_1,\ldots,x_k$ all tend to $x$, one has
    \[
        \bigoplus_{i=1}^{k}\xi^{d_i}(x_i)
        \longrightarrow \xi^d(x)
        .
    \]
\end{itemize}

For any pair of boundary points $x,y\in S^1$, let $(x,y)$ denote the open arc in $S^1$ from $x$ to $y$. For any $t\in(x,y)$ in this open arc, the Frenet property gives
\[
 \RR^n=\xi^i(x)\oplus\xi^{n-1-i}(y)\oplus\xi^1(t),\qquad \text{for every } 0\le i<n.
\]
Hence, under a basis compatible with the pair of transverse flags $(\xi x,\xi y)$, every nontrivial vector in \(\xi^1(t)\) has all $n$ coordinates  nonzero.
\begin{definition}
	An ordered basis \(\mathcal B_{xy}=\{e_0,\ldots,e_{n-1}\}\) is a \emph{positive basis} for $(x,y)$ if it is compatible with the pair of flags $(\xi x,\xi y)$  and some nontrivial vector in $\xi^1(t)$ has strictly positive coordinates.  
\end{definition}

	By continuity and the Frenet property, if this condition holds for one $t\in(x,y)$, then it holds for every $t\in(x,y)$. Any two positive bases for $(x,y)$ differ by positive rescalings and a simultaneous change of sign. The following property for positive basis is standard, and can be essentially found in \cite{BCL2020}. A matrix $A$ is \emph{totally positive} if every minor is positive.

\begin{lemma}
\label{lem: positivity}
	Suppose \(x,y,z,w\in S^1\) are distinct boundary points in positive cyclic order, or equivalently the open arcs satisfy $(x,y)\subset (w,z)$. Let \(\mathcal B_{xy}=(e_0,\ldots,e_{n-1})\) and
\(\mathcal B_{wz}=(f_0,\ldots,f_{n-1})\) be  positive bases, and let \(A\) be the matrix defined by
\[
  \begin{pmatrix} e_0 & \cdots & e_{n-1} \end{pmatrix}
  =
  \begin{pmatrix} f_0 & \cdots & f_{n-1} \end{pmatrix} A.
\]
Then exactly one of \(A\) and \(-A\) is totally positive.
\end{lemma} 
\subsection{Hitchin representations of $\Sigma^+$}
 A representation \(\eta:\pi_1(\Sigma^+)\to\SL_n(\RR)\) is a \emph{Hitchin representation} if it extends to a Hitchin representation of the closed surface $\Sigma$. In the remainder of this section, we fix a Hitchin representation \(\eta\) of $\Sigma^+$.

 \par The boundary $\partial\pi_1(\Sigma^+)$ is canonically embedded into $\partial\pi_1(\Sigma)\cong S^1$. The oriented boundary cuff $\gamma$ of $\Sigma^+$ gives an element of $\pi_1(\Sigma^+)$, denoted also by $\gamma$. Let $\gamma^{+}$ and $\gamma^-$ denote the attracting and repelling points in $S^1$ of $\gamma$. Thus, by boundary orientation, we obtain \(\partial \pi_1(\Sigma^+)\subset (\gamma^+,\gamma^-)\). From now on, we fix a positive basis $\mathcal B=\{e_0,\dots,e_{n-1}\}$  for the pair $(\gamma^+,\gamma^-)$.
 
\begin{definition}
	For any $\kappa\in \pi_1(\Sigma^+)$, the normalized matrix $M_\kappa$ is defined to be the matrix that represents $\eta(\kappa)$ under the basis $\mathcal B$, such that the first entry $(M_\kappa)_{00}$ is positive and $\|M_\kappa\|_{\max}=1$, where \(\|\cdot\|_{\max}\) is the maximum absolute value of the entries.
\end{definition}
The following is a direct corollary of Lemma \ref{lem: positivity}.
\begin{corollary}
\label{cor: prositicity}
Let $J$ be the matrix mapping $e_i$ to $(-1)^ie_{n-1-i}$. For any \(\kappa\in \pi_1(\Sigma^+)\setminus\langle\gamma\rangle\), there exists a totally positive matrix $A_\kappa$ such that $M_\kappa=A_\kappa J$.
\end{corollary}
\begin{proof}
By surface topology, the four boundary points $\gamma^+,\kappa(\gamma^-),\kappa(\gamma^+),\gamma^-$ are in positive cyclic order. Let  $e'_0,\dots,e'_{n-1}$ denote a positive basis for $(\gamma^-,\gamma^+)$, and let \(f_0,\ldots,f_{n-1}\) be a positive basis for \((\kappa \gamma^+,\kappa \gamma^-)\). Therefore,
\[
  \begin{pmatrix} e_0 & \cdots & e_{n-1} \end{pmatrix}
  =
  \begin{pmatrix} f_0 & \cdots & f_{n-1} \end{pmatrix} M_\kappa,
\]
and 
\[
\begin{pmatrix} e_0 & \cdots & e_{n-1} \end{pmatrix}
  =
  \begin{pmatrix} e'_0 & \cdots & e'_{n-1} \end{pmatrix} J,
\]
where $J=diag(1,-1,\dots)\cdot W$ and $W$ is the matrix reversing basis order. According to Lemma \ref{lem: positivity}, for some totally positive matrix $A$, we have
\[
\begin{pmatrix} e'_0 & \cdots & e'_{n-1} \end{pmatrix}
  =
  \begin{pmatrix} f_0 & \cdots & f_{n-1} \end{pmatrix} A.
\]
Combining the above equalities, we get $M_\kappa=AJ$. 
\end{proof}
\vspace{0.4cm}
The following compactness property will be used in the next subsection.
\begin{lemma}
\label{lem: compactness}
	Let $\kappa_\ell$ be a sequence of pairwise distinct elements of $\pi_1(\Sigma^+)\setminus\langle\gamma\rangle$ such that each $\kappa_\ell$ has minimal word length in its double coset $\langle\gamma\rangle\kappa_\ell\langle\gamma\rangle$. Then, after passing to a subsequence, there are $x,y\in S^1\setminus\{\gamma^+,\gamma^-\}$ such that $\kappa_\ell\to x$ and $\kappa_\ell^{-1}\to y$.
\end{lemma}
\begin{proof}
	Since $\kappa_\ell$ are pairwise distinct, there must be a subsequence satisfies the convergence condition $\kappa_\ell\to x$ and $\kappa_\ell^{-1}\to y$. It suffices to prove that $x,y\in S^1\setminus\{\gamma^+,\gamma^-\}$. In a free basis of $\pi_1(\Sigma^+)$, the minimality in $\langle\gamma\rangle\kappa_\ell\langle\gamma\rangle$ implies that both ends of $\kappa_\ell$ have no word $\gamma$ and $\gamma^{-1}$. This keeps $\kappa_\ell$ away from $\gamma^\pm$. 
\end{proof}
\subsection{Minor estimates}
Let  \(1\le k<n\), and put \(V_k:=\bigwedge^k\RR^n\) with ordered wedge basis \(\{e_I\}\), indexed by the \(k\)-element subsets \(I=\{i_1<\cdots<i_k\}\subset\{0,\ldots,n-1\}\). This induces a representation
\[
\wedge^k\eta:\pi_1(\Sigma^+)\to\SL(V_k).
\]
Then for any $\kappa\in\pi_1(\Sigma^+)$, the matrix $\wedge^kM_\kappa$ represents $\wedge^k \eta(\kappa)$ under the basis \(\{e_I\}\). This subsection is devoted to prove the following proposition. 
\begin{proposition}
\label{prop: M}
	For any $\kappa\in\pi_1(\Sigma^+)\setminus \langle\gamma\rangle$, every entry of $\wedge^kM_\kappa$ is nonzero, and $\wedge^kM_\kappa$ has only entries of sign $(-1)^{\sum_{i\in I}i}$ in the column $I$.
	\par There is a constant $\delta>0$ with the following property: if $\kappa$ is has shortest word length in its double coset, then the absolute value of every entry of 
	\[\wedge^kM_\kappa/\|\wedge^kM_\kappa\|_{\max}\] is bigger than $\delta$.
\end{proposition}
\begin{proof}
	The first property follows from Corollary \ref{cor: prositicity} and the definition of totally positivity. We are going to prove the second property by contradiction. Assume there is a sequence of such elements $\{\kappa_\ell\}_{\ell\in\mathbb N}$ such that
	\[
	\wedge^kM_{\kappa_\ell}/\|\wedge^kM_{\kappa_\ell}\|_{\max}\to M_\infty
	\]
	and $M_\infty$ has a zero entry. Since the norms $\|\cdot\|_{\max}$ are constantly equal to one, the matrix $M_\infty\neq 0$. According to Lemma \ref{lem: compactness}, we can further require that $\kappa_\ell\to x$ and $\kappa_\ell^{-1}\to y$ with  $x,y\in S^1\setminus\{\gamma^+,\gamma^-\}$. We claim that
\[
   \operatorname{im} M_\infty=\bigwedge\nolimits^k \xi^k(x),
   \qquad
   \ker M_\infty=\xi^{n-k}(y)\wedge\bigwedge\nolimits^{k-1}\RR^n,
\]
under the basis $(e_I)$. Combining this with $x,y\in S^1\setminus\{\gamma^+,\gamma^-\}$, we obtain that every entries in $M_\infty$ are nonzero. A contradiction.
\par Next, we prove the claim. Choose \(n\) distinct points \(t_1,\ldots,t_n\) away from \(y\) and vectors \(0\ne v_i\in\xi^1(t_i)\). Since the group action on the boundary is convergence, we have $\kappa_\ell t_i\to x$ for any $i\in{1,\dots,n}$. Frenet properties \cite{Labourie2006} implies that
 \begin{enumerate}
 	\item the \(v_i\) is a basis of \(V\), so their \(k\)-fold wedges \(v_I\) form a basis of \(\bigwedge^k V\),
 	\item and for any $I$ \[
   g_\ell\operatorname{span}(v_i:i\in I)
      =\oplus_{i\in I}\xi^1(\kappa_\ell t_i)
      \longrightarrow \xi^k(x).
\]
 \end{enumerate}
The second property implies that the lines spanned by \(g_\ell v_I\) tend to \(\bigwedge^k\xi^k(x)\).  Since \(M_\infty\ne0\), this proves the image formula and the rank assertion. The kernel formula can be proved similarly. This completes the proof.
\end{proof}

\section{Injective property of twisted representations}   
In this section, we show that the twisted representations constructed in Theorem \ref{thm:twist} are injective. Subsection \ref{sec: lemma} establishes our main technical lemma, called the contracting lemma. Subsection \ref{sec: cone} defines the cone $\Omega$ in Theorem \ref{thm:twist}. We prove the injective property in Subsection \ref{sec: injectiv}.
\subsection{The Contracting Lemma}
\label{sec: lemma}
Let $V$ be a $m$-dimensional vector space with basis $\{e_I\},I\in\mathcal I=\{0,\dots,m-1\}$. Let $\mathcal I=\mathcal I^+\sqcup\mathcal I^-$ be a partition into two nonempty subsets.  
\begin{definition}
	Let $\delta\in (0,1]$. Let $M$ and $D$ be $m\times m$ matrices. We define
	\begin{itemize}
		\item the matrix $M$ is said to be $\delta$-good of type (M) if $M$ has only positive entries in column $I\in\mathcal I^+$, has only negative entries in column $I\in\mathcal I^-$, and $|M_{IJ}|\geq \delta\|M\|_{\max}$ for any $I,J\in\mathcal I$.
		\item the matrix $D$ is said to be $\delta$-good of type $(D)$ if $D=\diag(d_I;I\in\mathcal I)$ is a positive diagonal matrix such that
		\[
		\max_{J\in\mathcal I^-}d_J\leq\tfrac{\delta^2}{8m}\max_{I\in\mathcal I^+}d_I.
		\]
	\end{itemize}
\end{definition}
The following lemma is the Contracting Lemma
\begin{lemma}\label{lem:blocks}
Let $\delta\in (0,1]$ and $L=4/\delta$, and let \(K_L\subset V\) be the closed cone consisting of vectors with positive coefficients \(x_I>0\) and \(x_I\le L x_J\) for all \(I,J\). If M is a $\delta$-good matrix of type (M) and $D$ is a $\delta$-good matrix of type $(D)$, then \(MD\) maps \(K_L\setminus\{0\}\) into \(K_{L/2}\setminus\{0\}\). Moreover, every \(x\in K_L\) satisfies
\begin{equation}\label{eq:growth}
 \|MDx\|\ \ge\
 \delta^2/8m\,\|M\|\,\|D\|\,\|x\|.
\end{equation}
\end{lemma}
\begin{proof}
For \(x\in K_L\setminus\{0\}\), set \(X_+:=\sum_{I\in\mathcal I^+} d_I x_I\). Since every entries in the columns $\mathcal I^-$ are negative,  for any index $J\in\mathcal I$ we have
\[
(MDx)_J\leq \sum_{I\in\mathcal I^+}\|M\|_{max} d_I x_I= \|M\|_{max}X_+.
\]
Since $D$ is $\delta$-good, we have $d_J\leq \tfrac{\delta^2}{8m}\max_{I\in\mathcal I^+}d_I$ for $J\in\mathcal I^-$. Combining this with $x_J\leq L \min_{I\in\mathcal I}x_I$, we obtain
\begin{equation}
\label{E5}
\sum_{J\in\mathcal I^-} d_J x_J \le m L\tfrac{\delta^2}{8m}\left(\max_{I\in\mathcal I^+}d_I\right)\left(\min_{I\in\mathcal I}x_I\right) \le \frac{\delta}{2} X_+.
\end{equation}
The matrix $M$ is $\delta$-good of type (M). This implies
\[
\begin{aligned}
	(MDx)_J&\geq \sum_{I\in\mathcal I^+}\delta\|M\|_{\max}d_Ix_I-\sum_{I\in\mathcal I^-}\|M\|_{\max}d_Ix_I\\
	&=\|M\|_{\max}\left(\delta X_+-\sum_{I\in\mathcal I^-}d_Ix_I\right)\geq \tfrac\delta 2\|M\|_{\max}X_+,
\end{aligned}
\]
where the last inequality follows from (\ref{E5}). This implies that $MDx\in K_{L/2}\setminus\{0\}$. Since \(\min_I x_I\ge\|x\|/(\sqrt{m}\,L)\), this implies $X_+\geq \|D\|\,\|x\|/(\sqrt{m}\,L)$. This yields~\eqref{eq:growth}.
\end{proof}
\subsection{Cone condition}
\label{sec: cone}
In the remainder of this paper, we define $k=1$ when $n$ is odd, and $k=2$ when $n$ is even. Let $\mathcal I^{(k)}$ be the set of all $k$-elements in $\{0,\dots,n-1\}$. For $k=1$, let $\mathcal I^{(k)}_+\subset\mathcal I^{(k)}$ denote the set of all even indexes. For $k=2$, let $\mathcal I^{k}_+\subset\mathcal I^{(k)}$ denote the set of all indexes $I={i_1<i_2}$ such that $(-1)^{i_1+i_2}=-1$. And let $\mathcal I^{(k)}_-=\mathcal I^{(k)}\setminus\mathcal I^{(k)}_+$.
\par Under the eigenbasis of \(C\), identify the Lie algebra of \(Z^0(C)\) with \(\mathfrak a=\{v\in\RR^n:\sum_{i=0}^{n-1}v_i=0\}\). Set \(p_i:=(w_i,v_i)\in\RR^2\) for \(0\le i<n\), and put \(p_I:=\sum_{i\in I}p_i\) for \(I\subset\{0,\ldots,n-1\}\).

\begin{lemma}\label{lem:weight}
There exists a nonempty open cone \(\Omega\subset\mathfrak a\) such that for every \(v\in\Omega\) there is \(\alpha=\alpha(v)>0\) satisfying
\begin{equation}\label{eq:gap}
 \max_{I\in\mathcal I_+^{(k)}}(u\cdot p_I)-
 \max_{J\in\mathcal I_-^{(k)}}(u\cdot p_J)
 \ \ge\ \alpha\|u\|_2
 \qquad\text{for all }u\in\RR^2.
\end{equation}
\end{lemma}
\begin{proof}
For a set of points $q_0, \cdots, q_N\in \RR^2$, denote by $\operatorname{Conv}\{q_1, \cdots, q_N\}$ their convex hull. By rescaling both sides of the inequality by $(\|u\|_2)^{-1}$ and the compactness of unit circle in $\RR^2$, we only need to prove 
$$\max_{I\in\mathcal I_+^{(k)}}(u\cdot p_I)-
 \max_{J\in\mathcal I_-^{(k)}}(u\cdot p_J)>0$$
 for all unit vector $u\in \RR^2$. This is equivalent to that all $p_J$ with $J\in\mathcal I_-^{(k)}$ are in the interior of $\operatorname{Conv}\{p_I: I\in\mathcal I_+^{(k)}\}$. We can also drop the assumption of $\sum_i w_i=\sum_i v_i=0$ from this geometric interpretation. 

When \(n\ge5\) is odd, \(\mathcal K_n=\{1\}\) and \(\mathcal I_+^{(1)}=\{0,2,\ldots,n-1\}\). Choose $p_0=(w_0, 0)$, $p_{n-1}=(w_{n-1}, 0)$, $p_2=(w_2, 1)$ and $p_l=(w_l, \epsilon)$ for all odd $l$. When $\epsilon>0$ small enough, all points $p_l$ with odd $l$ are in the interior of $\operatorname{Conv}\{p_0, p_2, p_{n-1}\}$. Such conclusion also holds for any point $v$ near $(0,\epsilon, 1, \epsilon, \cdots, 0)$. So this holds for an open cone $\Omega\subset \mathfrak a$. 

When \(n\) is even, we use the following fact for convex polygon.

Let \(P_1\subset\mathbb R^2\) be a convex polygon with \(n\geq 3\) distinct vertices \(p_0,\cdots,p_{n-1}\), indexed in cyclic boundary order. For any integer \(1\leq k\leq n-1\), define
\[
P_k:=\operatorname{Conv}\left\{
\sum_{i\in I}p_i:
I\subseteq\{0,\ldots,n-1\},\ |I|=k
\right\}.
\]
Then we have two properties about the convex polygon \(P_k\) 
\begin{enumerate}
\item It has exactly \(n\) vertices given by
\[
\operatorname{Vert}(P_k)=\left\{ 
\sum_{j=0}^{k-1}p_{i+j}: 0\leq i\leq n-1
\right\}.
\]
Here the indices are taken modulo \(n\). 
\item If \(I\subseteq\{0,\ldots,n-1\}\) has cardinality \(k\) and is not a cyclically consecutive block, then $\sum_{i\in I}p_i$ is  in the interior of $P_k$. 
\end{enumerate}

Back to our setting, we choose $v_i$ such that $p_0, p_1, \cdots, p_{n-1}$ form the vertices of a convex polygon indexed by cyclic boundary order. Then any index $I=\{i, i+1, \cdots, i+k-1\}$ are in $\mathcal I_+^{(k)}$ because $k$ and $n$ are even. So any other point $p_J$ for $J\in \mathcal I_-^{(k)}$ is in the interior of $P_k$. This proves the lemma. Here are some pictures showing the positions of $P_I$. 

\end{proof}

\subsection{Normal form, folded and injectivity}  
\label{sec: injectiv}
From now on, let $\Sigma=\Sigma^+\cup\Sigma^-$ be a closed surface, let $\gamma$ be the boundary of $\Sigma^+$. We have $\pi_1(\Sigma)=\pi_1(\Sigma^+)*_{\langle\gamma\rangle}\pi_1(\Sigma^-)$. According to the theory of amalgamated product \cite{Serre1980}, every \(\kappa\in\pi_1(\Sigma)\) is either
	\begin{itemize}
		\item conjugate into $\pi_1(\Sigma^\pm)$
		\item or conjugate to a word 
		\begin{equation}
			\label{E: normal form}\kappa_1\gamma^{m_1}\kappa_2\gamma^{m_2}\cdots\kappa_t\gamma^{m_t}
		\end{equation} such that $\kappa_i$ alternatively in $\pi_1(\Sigma^+)$ and  $\pi_1(\Sigma^-)$ and $\kappa_i$ is the shortest word in \(\langle\gamma\rangle\kappa_i\langle\gamma\rangle\).
	\end{itemize}
\begin{definition}
\label{def: folded}
	Let $\eta:\pi_1(\Sigma)\to \PSL_n(\RR)$ be an amalgamated Hitchin representation, and let $\eta^{\pm}$ denote the restricted representation on $\Sigma^\pm$. Thus $\eta^+$ and $\eta^-$ are two Hitchin representations sharing the same boundary $\gamma$. The representation $\eta$ is said to be folded if  $\eta^+$ and $\eta^-$ have a same positive basis on $\gamma$.
\end{definition}
\begin{remark}
	\label{rmk: folding}
Suppose \(\Sigma^+\) and \(\Sigma^-\) are homeomorphic. Let \(\operatorname{Fold}\colon\Sigma\to\Sigma^+\) be a folding map that is the identity on \(\Sigma^+\) and an orientation-reversing homeomorphism on \(\Sigma^-\) fixing \(\gamma\) pointwise, and let \(\operatorname{Fold}_*\colon\pi_1(\Sigma)\to\pi_1(\Sigma^+)\) be the induced homomorphism. Then for any Hitchin representation \(\eta_0\colon\pi_1(\Sigma^+)\to\SL_n(\RR)\), the representation
\[
 \eta:=\eta_0\circ\operatorname{Fold}_*\colon\pi_1(\Sigma)\longrightarrow\PSL_n(\RR)
\]
is an amalgamated Hitchin representation along \(\gamma\) and is folded.
\end{remark}

Suppose $\eta:\pi_1(\Sigma)\to\PSL_n(\RR)$ is an amalgamated Hithcin along $\gamma$ such that $\eta^+*\eta^-$. For any $h\in\omega$ and any integer $N$, we consider the twisted representation
\[
\eta_{\exp(Nh)}=\eta^+*\left(\exp(Nh)\eta^-\exp(-Nh)\right).
\]
Suppose $\eta$ is folded. Then let $\mathcal B$ be the common positive basis of $\eta^+$ and $\eta^-$. Let 
	\[
	\kappa=\kappa_1\gamma^{m_1}\kappa_2\gamma^{m_2}\cdots\kappa_t\gamma^{m_t}
	\] have normal form (\ref{E: normal form}). Then the operator $\wedge^k\eta_{\exp(Nh)}(\kappa)$ on $V_k$ is given by
	\begin{equation}
	\label{E: matrix normal form}
	T=\prod_{i=1}^t M_iD_i,
	\end{equation}
	where  $M_i=\wedge^k(M_{\kappa_i})$, and  $D_i=\wedge^k\left(C^{m_i}\exp\big((-1)^iNh\big)\right)$.
\begin{proposition}
\label{prop: MD matrices}
There exists $\delta\in (0,1]$ such that for every $h\in \Omega$ there exists an integer $N_0>0$ such that for any $N\geq N_0$ the twisted representation $\eta_{\exp(Nh)}$ satisfies the following property: 
	 \par The matrices $M_i$ are $\delta$-good of type (M), and the matrices $D_i$ are $\delta$-good of type (D).
\end{proposition}
\begin{proof}
Let $\delta$ be the constant from Proposition \ref{prop: M}. The goodness of $M_i$ follows directly from Proposition \ref{prop: M}. We are going to prove the goodness of $D_i$. Since the basis $\mathcal B$ is positive, $C$ is a positive diagonal matrix. This implies that $D_i$ are positive diagonal matrices. 
\par Let $h=(v_0,\dots,v_{n-1})$, $\log C=\diag(w_0,\dots,w_{n-1})$, and 
\[
C^{m_i}\exp\big((-1)^iNh\big)=\diag\left(d_I;I\in\mathcal I^{(k)}\right).
\]Recall that \(p_j:=(w_j,v_j)\in\RR^2\) for \(0\le j<n\), and \(p_I:=\sum_{j\in I}p_i\) for \(I\subset\{0,\ldots,n-1\}\). Based on those notations, for any $I$ we have
\[
\log d_I=(m_i\log C+(-1)^iNh)_I=(m_i,(-1)^iN)\cdot p_I.
\]
According to Lemma~\ref{lem:weight}, there exists \(\alpha>0\) such that 
\[
\max_{I\in\mathcal I_+^{(k)}}(u\cdot p_I)-
 \max_{J\in\mathcal I_-^{(k)}}(u\cdot p_J)
 \ \ge\ \alpha\|u\|_2
 \qquad\text{for all }u\in\RR^2.
 \]
 Taking $u=(m_i,(-1)^iN)$ and combining the above two estiamte, we obtain that 
 \begin{equation}\label{eq:bad}
 \max_{J\in\mathcal I_-^{(k)}} d_J
 \ \leq\ e^{-\alpha\sqrt{m_i^2+N^2}}\max_{I\in\mathcal I_+^{(k)}} d_I\leq e^{-\alpha N}\max_{I\in\mathcal I_+^{(k)}} d_I.
\end{equation}
 By taking sufficiently large $N_0$, we get $e^{-\alpha N}\leq \delta^2/8 dim(V_k)$ for any $N\geq N_0$. This completes the proof.

\end{proof}
 
\begin{corollary}
	Under the hypotheses of Proposition \ref{prop: MD matrices}. The twisted representation $\eta_{\exp(Nh)}$ is faithful. 
\end{corollary}
\begin{proof}
	Let \(u\in\pi_1(\Sigma)\setminus\{1\}\). If \(u\) has alternating normal form \ref{E: normal form}, let \(T\) be the operator in~\eqref{E: matrix normal form}. The image of \(K_{L/2}\setminus\{0\}\) in \(\mathbb P(V_k)\) is a compact subset of the interior of the image of \(K_L\setminus\{0\}\), and by Lemma~\ref{lem:blocks} $T$ maps \(K_L\setminus\{0\}\) into \(K_{L/2}\setminus\{0\}\). Consequently \(T\) cannot be a scalar operator on \(V_k\), so the representation of $u$ is nontrivial. If \(u\ne 1\) is conjugate into \(\pi_1(\Sigma^\pm)\), then the representation of $u$ is nontrivial because \(\eta^\pm\) are Hitchin representations. Hence the twisted representation is faithful.
\end{proof}

\section{Anosov property of twisted representations}

In this section, we prove Theorem \ref{thm:twist}. Assume $\rho$ is a twisted representation satisfying the hypotheses of Proposition \ref{prop: MD matrices}. We are going to prove that $\rho$ satisfies the Anosov property.  

\subsection{Anosov representations}
Let $\pi_1(\Sigma)$ be the surface group. For $\kappa\in \pi_1(\Sigma)$, we denote $|\kappa|$ to be the word length of $\kappa$. Let
$\sigma_1(U)\geq\cdots\geq \sigma_n(U)>0$ denote the singular values of $U$, and let $\lambda_1(U),\ldots,\lambda_n(U)$ be the complex eigenvalues ordered by decreasing absolute value.
\begin{definition}
Let $k\in\{1,\dots,n-1\}$. A representation $\rho:\pi_1(\Sigma)\to\PSL_n(\mathbb R)$ is $P_k$-Anosov, if there exist constants $c_1>0$ and $c_2\geq 0$ such that, for every $\kappa\in\pi_1(\Sigma)$
\begin{equation}
    \log\frac{\sigma_k(\rho(\kappa))}{\sigma_{k+1}(\rho(\kappa))}
    \geq c_1|\kappa|-c_2.
    \label{eq:projective-anosov-gap}
\end{equation}
\end{definition}
A Hitchin representation is $P_k$-Anosov for any $k$. A representation $\rho$ is $P_k$-Anosov if and only if $\wedge^k\rho$ is $P_1$-Anosov. The following criterion can be found in \cite{KasselPotrie2022}.
\begin{proposition}
\label{prop: criterion}
For $\kappa\in\pi_1(\Sigma)$, the stable word length of $\kappa$ is defined to be $|\kappa|_{stab}=\lim_{\ell\to\infty}\tfrac{|\kappa^\ell|}{\ell}$. A representation $\rho$ is $P_1$-Anosov if and only if there exists a constant $c>0$ such that for any $\kappa\in\pi_1(\Sigma)$
\[
    \log\frac{|\lambda_1(\rho\kappa)|}{|\lambda_2(\rho\kappa)|}\geq c|\kappa|_{stab}.\]

\end{proposition}

\subsection{Estimating the inefficiency}
In hyperbolic geometry, an inefficiency $\Delta$ is the difference between the length of a piecewise geodesic closed curve and the length of the corresponding closed geodesic, see \cite{KM-correction}. The following lemma is an analogue of this. 
\begin{lemma}
\label{lem: inefficiency}
	For $T=\prod_{i=1}^t M_iD_i$, we define the inefficiency to be
	\[
	\Delta:=\sum\log\frac{\sigma_1(M_i)}{\sigma_2(M_i)}+\sum\log \frac{\sigma_1(D_i)}{\sigma_2(D_i)}-\log\frac{|\lambda_1(T)|}{|\lambda_2(T)|}.
	\]
	Suppose $M_i$ are $\delta$-good matrices of typer (M) and $D_i$ are $\delta$-good matrices of type (D). Then, there exists a constant $C=C(\delta)>0$ such that $\Delta\leq Ct$.
\end{lemma}
\begin{proof}
	Since \(|\lambda_1(T)\lambda_2(T)|\) is the largest eigenvalue of \(\wedge^2 T\), we have 
\[|\lambda_1(T)\lambda_2(T)|\leq \sigma_1(\wedge^2T).\]
Combining this with $\sigma_1(AB)\leq\sigma_1(A)\sigma_1(B)$ and $\sigma_1(\wedge^2 A)=\sigma_1(A)\sigma_2(A)$, we get
\begin{equation}
\label{E10}
	|\lambda_1(T)\lambda_2(T)|\leq \prod_i \sigma_1(M_i)\sigma_2(M_i)\sigma_1(D_i)\sigma_2(D_i).
\end{equation}	
	Next, we are going to estimate the value of $\lambda_1(T)$. The linear transformation $T$ preserves the positive convex cone $K_L$. According to the Perron-Frobenius Theorem, there exists a eigenvector $v_0\in K_L$ achieving the maximal eigenvalue $\lambda_1(T)$.  Applying \eqref{eq:growth} iteratively on \(v_0\) gives 
	\[|\lambda_1(T)|\cdot\|v_0\|=\|Tv_0\|\ge\theta^t\prod_{i=1}^t\|M_{i}\|\,\|D_i\|\,\|v_0\|.\]
	Since $\|A\|=\sigma_1(A)$, we obtain
	\[
	|\lambda_1(T)|\geq \theta^t\prod_{i=1}^t\sigma_1(M_{i})\sigma_1(D_i).
	\]
	Combining this with (\ref{E10}), we get $\Delta\leq \log(\theta^{-1})t$. Let $C=\log(\theta^{-1})$.
\end{proof}

\begin{corollary}
\label{coro: first estiamte}
There exist constants $c_1,c_2>0$ with the following property. Suppose $\kappa=\kappa_1\gamma^{m_1}\kappa_2\gamma^{m_2}\cdots\kappa_t\gamma^{m_t}$ is of form (\ref{E: normal form}). Then 
\[
\log\frac{|\lambda_1(\wedge^k\rho(\kappa)|}{|\lambda_2(\wedge^k\rho(\kappa)|}\geq c_1|\kappa|_{stab}-c_2t,
\]
where $k=1$ for $n$ odd, and $k=2$ for $n$ even.
\end{corollary}
\begin{proof}
Let $L_1=\sum_{i=1}^t|\kappa_i|$ and $L_2=\sum_{i=1}^t|m_i|$. We have
\begin{equation}
\label{E: word length}
 |\kappa|_{stab}\leq |\kappa|\leq L_1+L_2.
\end{equation}
Let 
\[
T=\wedge^k\rho(\kappa)=\prod_{i=1}^tM_iD_i
\]
be as in (\ref{E: matrix normal form}). Since the representations \(\eta^\pm\) are Hitchin and thus $P_k$-Anosov for any $k$, there exist constants \(c_1>0 \) and \(c_2\geq 0\) such that
\[
 \log\frac{\sigma_1(M_i)}{\sigma_{2}(M_i)}
    \geq c_1|\kappa_i|-c_2,
\]
for any $i=1,\dots,t$. Directly diagonal computation gives that there exists a constant $\beta_1>0$ and $\beta_2\geq 0$ such that
\[
\log\frac{\sigma_1(D_i)}{\sigma_{2}(D_i)}
    \geq \beta_1 |m_i|-\beta_2.  
    \]
Combining this with Lemma \ref{lem: inefficiency}, we completes the proof.
\end{proof}
\subsection{Proof of Theorem \ref{thm:twist}}
 We are going to prove the Anosov property.
By Proposition \ref{prop: criterion}, it suffices to prove that there exists \(c>0\) such that for every \(\kappa\in\pi_1(\Sigma)\),
\begin{equation}
\label{E14}
 \log\frac{|\lambda_1(\bigwedge^k\rho(\kappa))|}{|\lambda_2(\bigwedge^k\rho(\kappa))|}\ge c|\kappa|_{\mathrm{stab}}.
\end{equation}

When \(\kappa\) is conjugate into the subgroups \(\pi_1(\Sigma^\pm)\), applying  the \(P_k\)-Anosovness of \(\eta^\pm\) gives \eqref{E14}. If $\kappa$ can not be conjugate into $\pi_1(\Sigma^\pm)$, then \(\kappa\) can be conjugated to the normal form  \eqref{E: normal form}. Since the conjugation does not change the stable word length and the eigenvalues, we assume that
\[
\kappa=\kappa_1\gamma^{m_1}\kappa_2\gamma^{m_2}\cdots\kappa_t\gamma^{m_t}.
\] 
According to Corollary \ref{coro: first estiamte}, we have
\begin{equation}
\label{E15}
\log\frac{|\lambda_1(\wedge^k\rho(\kappa)|}{|\lambda_2(\wedge^k\rho(\kappa)|}\geq c_1|\kappa|_{stab}-c_2t.
\end{equation}
Therefore, it suffices to prove that there exists a constant $c_3>0$ such that
 \begin{equation}
 \label{E16}
 \log\frac{|\lambda_1(\wedge^k\rho(\kappa)|}{|\lambda_2(\wedge^k\rho(\kappa)|}\geq c_3t.
 \end{equation}
Combining (\ref{E15}) and (\ref{E16}) and letting $c=c_1/(1+\tfrac{c_2}{c_3})$ implies (\ref{E14}).  Estimate (\ref{E16}) follows from the following quantified version of the Perron-Frobenius Theorem.
\begin{lemma}[Birkhoff \cite{Birkhoff1957}]
	There exists a constant $q\in (0,1)$ such that the following holds. Suppose $B_1,\dots, B_t$ are linear transformations mapping the cone $K_L$ into $K_{L/2}$. Then the linear transformation $T=\prod_{i=1}^tB_i$ satisfies that $|\lambda_2(T)/\lambda_1(T)|\leq q^t$.
\end{lemma}
Recall that $\wedge^k\rho(\kappa)=\prod_{i=1}^tM_iD_i$ and every $M_iD_i$ maps $K_L$ into $K_{L/2}$. Using the above lemma with $B_i=M_iD_i$, we get Estimate (\ref{E16}). This completes the proof.

\section{Tool use}
The authors used LLM to assist with reference searches and proof verification. The authors take full responsibility for the content of the paper.

\end{document}